\documentclass[a4paper,11pt]{article}
\usepackage{cmap}
\usepackage[OT1]{fontenc}
\usepackage[utf8]{inputenc}
\usepackage[english]{babel}
\DeclareUnicodeCharacter{2116}{No.}
\usepackage{grffile}
\usepackage{tikz}
\usepackage{tikz-cd}
\usetikzlibrary{cd}
\usetikzlibrary{babel}
\usepackage{quiver}

\usepackage{faktor}
\usepackage{amsmath,amsfonts,amssymb,amsthm,mathtools}
\usepackage{icomma}
\usepackage{mathtools}
\usepackage{amsthm}
\theoremstyle{definition}
\newtheorem{Definition}{Definition}

\newtheorem*{Definition*}{Definition}
\newtheorem*{Example*}{Example}

\theoremstyle{plain}
\newtheorem{Lemma}{Lemma}
\newtheorem{Theorem}{Theorem}
\newtheorem*{Theorem*}{Theorem}
\newtheorem*{Lemma*}{Lemma}

\theoremstyle{remark}

\newtheorem*{Proof*}{Proof}
\newtheorem{Remark}{Remark}
\newtheorem*{Remark*}{Remark}

\usepackage{euscript}
\usepackage{mathrsfs}
\usepackage{tabularx}
\makeatletter
\newcommand\thefontsize{The current font size is: \f@size pt}
\makeatother
\makeatletter
\renewcommand\Huge{\@setfontsize\Huge{14pt}{10}}
\renewcommand\huge{\@setfontsize\huge{14pt}{10}}
\renewcommand\Large{\@setfontsize\Large{14pt}{10}}
\renewcommand\large{\@setfontsize\large{12pt}{10}}
\makeatother

\usepackage[left=3cm,right=1.5cm,top=2cm,bottom=2cm,bindingoffset=0cm]{geometry}
\usepackage{enumitem}

\usepackage{caption}
\usepackage{graphicx}
\graphicspath{{images/}{images2/}}
\usepackage{wrapfig}
\usepackage{import}
\usepackage{xifthen}
\usepackage{pdfpages}

\usepackage{array,tabularx,tabulary,booktabs}
\usepackage{longtable}
\usepackage{multirow}

\usepackage{multirow}

\usetikzlibrary{graphs,graphs.standard}
\usepackage{fancyhdr}
\usepackage{float}
\usepackage{gensymb}
\usepackage{caption}
\usepackage{listings}
\usepackage[unicode, pdftex]{hyperref}
\hypersetup{
    colorlinks,
    citecolor=black,
    filecolor=black,
    linkcolor=black,
    urlcolor=black,
    pdftitle={Crossed simplicial groups and combinatorial formulas for characteristic classes},
    pdfauthor={Philipp Polyakov},
    pdflang={en}
}
\usepackage{indentfirst}
\makeatletter
\renewcommand\large{\@setfontsize\large{12pt}{14pt}}
\renewcommand\Large{\@setfontsize\Large{14.4pt}{18pt}}
\renewcommand\huge{\@setfontsize\huge{20.74pt}{25pt}}
\renewcommand\Huge{\@setfontsize\Huge{24.88pt}{30pt}}
\renewcommand\section{\@startsection{section}{1}{\z@}%
  {-2.7ex \@plus -1ex \@minus -.2ex}%
  {1.2ex \@plus .2ex}{\normalfont\Large\bfseries}}
\renewcommand\subsection{\@startsection{subsection}{2}{\z@}
  {-2.2ex \@plus -.8ex \@minus -.2ex}%
  {.9ex \@plus .2ex}{\normalfont\large\bfseries}}
\renewcommand\subsubsection{\@startsection{subsubsection}{3}{\z@}%
  {-1.8ex \@plus -.6ex \@minus -.2ex}%
  {.7ex \@plus .2ex}{\normalfont\normalsize\bfseries}}
\makeatother

\long\def\RenderEnglishAnnotation#1\textbf#2#3\textit#4#5\\[#6]#7\end#8\newpage{%
  \begin{center}
    {\Large\bfseries #2\par}
    \vspace{.65em}
    {\normalsize\itshape #4\par}
  \end{center}
  \begin{abstract}
    \normalsize
    #7
  \end{abstract}
}
\ExplSyntaxOn
\cs_new_protected:Npn \PrintEnglishAnnotation
  {
    \file_get:nnN { parts/Annotation.tex } { \ExplSyntaxOff } \l_tmpa_tl
    \exp_after:wN \RenderEnglishAnnotation \l_tmpa_tl
  }
\ExplSyntaxOff

\begin{document}
\PrintEnglishAnnotation
\newpage

\begingroup
  \small
  \tableofcontents
\endgroup
\medskip

\section{Introduction}
\label{sec:Chapter0} \index{Chapter0}
Crossed simplicial groups were developed in the context of cyclic homology, independently of combinatorial methods in homotopy theory. The corresponding approaches were presented in the classical works \cite{CROSSED_SIMPLICIAL_GROUPS_AND_THEIR_ASSOCIATED_HOMOLOGY}, \cite{Cyclic_homology}, \cite{KRASAUSKAS_SKEW_SIMPLICIAL_GROUPS}.

In 2024, Nikolai Mn\"ev, in his paper $\cite{mnëv2024kz2circularpermutations}$, discovered a remarkable connection between Connes' cyclic category and a combinatorial model for the classifying space $BU(1)$ through the construction of an oriented cyclic necklace. We generalize this construction and thereby prove Theorem $\ref{general_coset_classifying_thm}$. As particular cases, it yields combinatorial models for the spaces $\mathbb{RP}^\infty \sim B\mathbb{Z}_2$, $\mathbb{CP}^\infty \sim BU(1)$, and $BO(2)$, with finitely many simplices in each dimension. Mn\"ev's construction is recovered in this model as the particular case of $\mathbb{CP}^\infty$.

Since the number of simplices in each dimension is finite, the simplicial cohomology of these spaces can be computed explicitly. We are particularly interested in the space $BO(2)$. The set of $n$-simplices in its combinatorial model is $HD_{n+1}$, the set of right cosets of the hyperoctahedral group by the dihedral subgroup, and the combinatorial formulas for the universal characteristic classes in dimensions 1 and 2 are as follows:
\begin{equation*}
	w_1(\left [(01),(11)\right]_{ \circlearrowright}) = 0, \qquad w_1(\left [(01),(-11)\right ]_{ \circlearrowright}) = 1.
\end{equation*}
\begin{table}[h!]
	\begin{center}
		\begin{tabular}{|l|c|c|c|}
			\hline
			2-simplex $\tau \in H_3/D_3$ & $w_1 \smile w_1$ & $w_2$ & $w_1 \smile w_1 + w_2$ \\ \hline
			$\left [(012),(1,1,1)\right]_{\circlearrowright}$ \textit{(degenerate)}    & 0 & 0 & 0 \\ \hline
			$\left [(012),(1,1,-1)\right]_{\circlearrowright}$ \textit{(degenerate)}   & 0 & 0 & 0 \\ \hline
			$\left [(012),(1,-1,1)\right]_{\circlearrowright}$                      & 1 & 1 & 0 \\ \hline
			$\left [(012),(1,-1,-1)\right]_{\circlearrowright}$                     & 0 & 1 & 1 \\ \hline
			$\left [(012),(-1,1,1)\right]_{\circlearrowright}$ \textit{(degenerate)}  & 0 & 0 & 0 \\ \hline
			$\left [(012),(-1,1,-1)\right]_{\circlearrowright}$                     & 1 & 0 & 1 \\ \hline
			$\left [(012),(-1,-1,1)\right]_{\circlearrowright}$                     & 0 & 1 & 1 \\ \hline
			$\left [(012),(-1,-1,-1)\right]_{\circlearrowright}$                    & 0 & 1 & 1 \\ \hline
		\end{tabular}
	\end{center}
\end{table}

This result largely follows Nikolai Mn\"ev's construction developed in $\cite{mnëv2024kz2circularpermutations}$. Section 2 is devoted to the proof of this theorem and related statements.

In Section 3, for every simplicial circle bundle $\mathbf{S}^1 \hookrightarrow \mathbf{E}\xrightarrow{\mathbf{p}}\mathbf{B}$ of semi-simplicial sets whose base satisfies $d_i(\mathbf{\Delta}[k]) \neq d_j(\mathbf{\Delta}[k])$ for all $i \neq j$ and $k$-simplices $\mathbf{\Delta}[k]$, we construct an explicit classifying map into the space $\mathbf{HD}$. To this end, we develop the construction of an unoriented necklace, generalizing \cite{mnëv2019minimaltriangulationscirclebundles}. This map is described in terms of minimal bundles. Finally, the paper ends with a description of how an arbitrary simplicial circle bundle can be reduced to a minimal one using the spindle contraction trick described in \cite{mnëv2019minimaltriangulationscirclebundles}.
\subsection{Simplicial sets}
\begin{Definition}
	The category $\mathbf{\Delta}$, whose objects are sets of the form $\left[n \right] = \left\lbrace 0,1,2,3 \dots n \right\rbrace $ and whose morphisms are nondecreasing maps, is called the simplicial category.
\end{Definition}
Consider two types of arrows in the simplicial category: $\delta_i^n : \left[ n \right] \rightarrow \left[ n+1 \right] $
and $\sigma_i^n : \left[ n+1 \right]  \rightarrow \left[ n \right] $, defined as follows: $\delta_i^n\left\lbrace 0, \dots, n \right\rbrace = \left\lbrace 0, \dots, \hat{i}, \dots, n+1 \right\rbrace $.
This means that $\delta_i^n$ maps $\left[ n \right] $ monotonically into $\left[ n+1 \right]$, omitting $i$ from its image.
$\sigma_i^n\left( i \right) = \sigma_i^n \left(i+1 \right)$, and the values of the function at the other arguments are chosen so that $\sigma_i^n$ is strictly increasing on $\left[ n + 1 \right] \setminus \left\lbrace i \right\rbrace $.
In what follows, the index $n$ will be omitted whenever it can be recovered unambiguously from the context.

In the simplicial category, every arrow $f: \left[ n \right] \rightarrow \left[ n' \right]$ has a unique decomposition of the form:
\begin{equation*}
	f = \delta_{i_1}\circ \dots \circ \delta_{i_k} \circ \sigma_{j_1} \circ \dots \circ \sigma_{j_h},
\end{equation*}
where the integers $h$ and $k$ satisfy $n-h +k = n'$, and the strings of indices $i$ and $j$ satisfy $n' \geq i_1 > \dots > i_k \geq 0$ and $0 \leq j_1 < \dots < j_h < n$ \cite[p.~206]{Mac_Lane_Categories_for_the_working_mathematician}.

\begin{Definition}
A contravariant functor $X: \mathbf{\Delta}^{op} \rightarrow \mathbf{Sets}$ is called a simplicial set. More generally, for an arbitrary category $\mathcal{C}$, a functor $X:\mathbf{\Delta}^{op} \rightarrow \mathcal{C}$ is called a simplicial object in $\mathcal{C}$.
\end{Definition}
The simplicial category has a subcategory $\mathbf{\underline{\Delta}} \subset \mathbf{\Delta} $ generated by injective arrows alone.
\begin{Definition}
	A contravariant functor $X: \mathbf{\underline{\Delta}}^{op} \rightarrow \mathbf{Sets}$ is called a semi-simplicial set. More generally, for an arbitrary category $\mathcal{C}$, a functor $X:\mathbf{\underline{\Delta}}^{op} \rightarrow \mathcal{C}$ is called a semi-simplicial object in $\mathcal{C}$.
\end{Definition}
We denote the category of simplicial sets by $\widehat{\mathbf{\Delta}}$ and the category of semi-simplicial sets by $\widehat{\mathbf{\underline{\Delta}}}$ (the morphisms are natural transformations). There is a forgetful functor from simplicial sets to semi-simplicial sets, $F: \widehat{\mathbf{\Delta}} \rightarrow \widehat{\mathbf{\underline{\Delta}}} $. It forgets all degeneracy operators. It has a left adjoint (free) functor $G: \widehat{\mathbf{\underline{\Delta}}} \rightarrow \widehat{\mathbf{\Delta}} $, which adds degeneracies. The category in which all bundles will subsequently be considered is the full subcategory of simplicial sets generated by the image of the functor $G$.
\par
Morphisms in the simplicial category can be viewed as affine maps of standard simplices. Let $\varphi \in Hom_{\mathbf{\Delta}}(\left[ n \right],\left[ m \right])$ be a morphism. Then there is a unique morphism $\Delta^n \rightarrow \Delta^m$ defined on vertices by $i \mapsto \varphi(i)$ and extended affinely to all points of the simplex.
\par
Since the simplicial category is generated by the families of morphisms $\delta$ and $\sigma$, a simplicial object is specified by the values of the corresponding functor on all $\left[ n \right]$ and on the arrows $d_i , s_i$ (the arrows dual to $\delta_i$ and $\sigma_i$, respectively). We denote the value of the functor $X$ on the object $\left[ n \right]$ by $X_n$, the value of the functor $X$ on the morphism $\varphi: \left[ n \right] \rightarrow \left[ m \right]$ by $\varphi^*$, and the affine map of simplices induced by $\varphi$ by $\varphi_* : \Delta^n \rightarrow \Delta^m$ ($\varphi_*$ is defined on the vertices of the $n$-simplex by $\varphi$ and extended affinely to the remaining points).
The notion of geometric realization is closely associated with every simplicial object.
\begin{Definition}
	Let $X: \mathbf{\Delta}^{op} \rightarrow \mathbf{Sets}$ be a simplicial set. The geometric realization of $X$ is the topological space $|X| =\faktor{\bigsqcup_{n \geq 0} X_n \times \Delta^n}{\sim} $, where $\sim$ is the smallest equivalence relation containing the identifications $(\varphi^* x, s) \sim (x, \varphi_* s)$.
\end{Definition}

\subsection{Crossed simplicial groups}
\begin{Definition}\cite{CROSSED_SIMPLICIAL_GROUPS_AND_THEIR_ASSOCIATED_HOMOLOGY}, \cite[p.~212]{Cyclic_homology}
	A sequence of groups $\left\lbrace G_n \right\rbrace_{n \geq 0} $ is called a crossed simplicial group if there exists a small category $\mathbf{\Delta G}$ with the following properties. (A category is small if all its morphisms form a set.)
	\par
	1) The objects of $\mathbf{\Delta G}$ are $\left[ n \right]$, $n \geq 0$,
	\par
	2) $\mathbf{\Delta G}$ contains $\mathbf{\Delta}$ as a subcategory,
	\par
	3)$Aut_{\mathbf{\Delta G}}(\left[ n \right]) = G_n^{op}$ (the opposite group of $G_n$),
	\par
	4) Every morphism in $\mathbf{\Delta G}$ can be written uniquely as $\varphi \circ h$, where $\varphi \in Hom_{\Delta}(\left[ m \right], \left[ n \right])$ and $h \in G_m^{op}$.
\end{Definition}

The last axiom implies that, for every element $g \in G_n$ and every $\phi \in Hom_{\Delta}(\left[ m \right], \left[ n \right])$, there exist unique $\phi^*(g) \in G_m$ and $g_* (\phi) \in Hom_{\Delta}(\left[ m \right], \left[ n \right])$ such that $g \circ \phi = g_*(\phi) \circ \phi^*(g)$.

\[\begin{tikzcd}
	{\left[ m \right]} && {\left[ n \right]} \\
	\\
	{\left[ m \right]} && {\left[ n \right]}
	\arrow["\phi", from=1-1, to=1-3]
	\arrow["{\phi^*(g)}"', dashed, from=1-1, to=3-1]
	\arrow["{g \circ \phi }"{description}, from=1-1, to=3-3]
	\arrow["{g \in G_n^{op}}", from=1-3, to=3-3]
	\arrow["{g_*(\phi)}"', dashed, from=3-1, to=3-3]
\end{tikzcd}\]
Crossed simplicial groups are themselves simplicial sets. Indeed, for every crossed simplicial group $G_*$, there is a functor $G:\mathbf{\Delta}^{op} \rightarrow \mathbf{Sets}$ defined by $G(\left[ n \right]) = G_n , G(\phi) = \phi^* : G_n \rightarrow G_m$. The functoriality of these assignments follows from the lemma below. Thus, it also makes sense to speak of the geometric realization of a crossed simplicial group.
We use the same symbol $G_*$ for a crossed simplicial group and the simplicial set obtained from it. The context will make clear which of these objects is meant.
\begin{Lemma}\label{Com equaties}
	In every crossed simplicial group, the functions $g_*: Hom_{\mathbf{\Delta}}(\left[ m \right], \left[ n \right]) \rightarrow Hom_{\mathbf{\Delta}}(\left[ m \right], \left[ n \right])$ and $\phi^*: G_n^{op} \rightarrow G_m^{op}$, for $g \in G_n^{op}$ and $\phi \in Hom_{\mathbf{\Delta}}(\left[ m \right], \left[ n \right])$, satisfy the following relations:
	\par
	1)$(\phi \circ \phi')^*(g) = \phi'^*(\phi^*(g))$,
	\par
	2)$(g \circ g')_*(\phi) = g_*(g'_*(\phi))$,
	\par
	3)$g_*(\phi \circ \phi') = g_*(\phi) \circ (\phi^*(g))_*(\phi')$,
	\par
	4)$\phi^*(g \circ g')= (g'_*(\phi))^*(g) \circ \phi^*(g')$,
	\par
	5)$(id_n)^*(g) = g$ and $\phi^*(1_n) = 1_m$,
	\par
	6)$(1_n)_* \phi = \phi $ and $g_*(id_n) = id_n$.
	\par
	Moreover, a family of groups $\left\lbrace G_n \right\rbrace_{n \geq 0}$ equipped with two functions $g_*$, $\phi^*$ satisfying these relations defines a crossed simplicial group \cite[Proposition 1.6]{CROSSED_SIMPLICIAL_GROUPS_AND_THEIR_ASSOCIATED_HOMOLOGY}.
\end{Lemma}

Let us prove, for example, the first and third statements.
Write the associativity of composition as $g \circ(\phi \circ \phi') = (g \circ\phi)\circ \phi' $. Transform the expression on the left:
$g \circ (\phi \circ \phi') = g_*(\phi \circ \phi')  \circ (\phi \circ \phi')^*(g)$. Now transform the expression on the right: $(g \circ \phi ) \circ \phi' = (g_*(\phi)\circ \phi^*(g)) \circ \phi' = g_*(\phi) \circ (\phi^*(g) \circ \phi') = g_*(\phi) \circ ((\phi^*(g))_*(\phi') \circ \phi'^*(\phi^*(g))) = g_*(\phi) \circ (\phi^*(g))_*(\phi') \circ \phi'^*(\phi^*(g)) $.
Equate these two expressions:
$\underbrace{g_*(\phi \circ \phi')}_{\in Hom(\ldots,\ldots)}  \underbrace{\circ (\phi \circ \phi')^*(g)}_{\in G_{\ldots}} =\underbrace{ g_*(\phi) \circ (\phi^*(g))_*(\phi')}_{\in Hom(\ldots,\ldots)} \underbrace{\circ \phi'^*(\phi^*(g))}_{\in G_{\ldots}}$.
Thus, the same morphism in $\mathbf{\Delta G}$ has been decomposed into a composite of elements of $Hom_{\mathbf{\Delta}}(\ldots, \ldots)$ and $G_{\ldots}$, but axiom 4 requires this decomposition to be unique. Hence $(\phi \circ \phi')^*(g) = \phi'^*(\phi^*(g))$ and $g_*(\phi \circ \phi') = g_*(\phi) \circ (\phi^*(g))_*(\phi')$, proving properties 1 and 3.

As with simplicial objects, for a crossed simplicial group $\mathbf{G}_*$ one can consider a $\mathbf{G}_*$-object.

\begin{Definition}
	Let $\mathbf{G}_*$ be a crossed simplicial group and $\mathbf{\Delta G}$ its associated category.
	A contravariant functor $X:(\mathbf{\Delta G})^{op} \rightarrow \mathcal{C}$ is called a $\mathbf{G}_*$-object in the category $\mathcal{C}$.
\end{Definition}
As with simplicial objects, we write $X_n = X(\left[ n \right])$, $\phi^* :X_n \rightarrow X_m = X(\phi)$. In the category $\mathbf{\Delta G}$, we had the operators $\phi^* : G_n^{op} \rightarrow G_m^{op}$ and $g_* : Hom_{\mathbf{\Delta}}(\left[ m \right],\left[ n \right]) \rightarrow Hom_{\mathbf{\Delta}}(\left[ m \right],\left[ n \right])$ for $\phi \in Hom_{\mathbf{\Delta}}(\left[ m \right],\left[ n \right]), g \in G_n^{op}$. In the opposite category, these become $g^*:  Hom_{\mathbf{\Delta}^{op}}(\left[ m \right],\left[ n \right]) \rightarrow Hom_{\mathbf{\Delta}^{op}}(\left[ m \right],\left[ n \right]) $, $\phi_*: G_n \rightarrow G_m $, $\phi \in  Hom_{\Delta^{op}}(\left[ m \right],\left[ n \right]))$ (the stars change position). Moreover, for every simplicial set $X: \mathbf{\Delta}^{op} \rightarrow \mathbf{Sets}$, the image of the arrow $\phi$ will be denoted by $\phi_*$. It is often convenient, however, to consider morphisms directly in $\mathbf{\Delta}^{op}$. Sometimes we will write a morphism $\phi \in \mathbf{\Delta}^{op}$ without a star. Then, for a simplicial set $X:\mathbf{\Delta}^{op} \rightarrow \mathbf{Sets}$, its value on $\phi$ will be denoted by $\phi_*$, while the standard map of affine simplices induced by $\phi$ will be denoted by $\phi^*$. Also, for $g \in Aut_{\mathbf{\Delta G}}(\left[ n \right])$ and a $\mathbf{G}_*$-set $X$, the image $X(g)$ will be denoted by $g^*$. In what follows, this will not conflict with the use of $g^*$ for the action on $Hom_{\mathbf{\Delta}^{op}}(\left[ m \right],\left[ n \right])$. This notation is the same as in \cite{Cyclic_homology}.

\begin{center}
	\begin{tabular}{|c|c|c|c|}
		\hline
		Morphism in $\mathbf{\Delta}$ & Morphism in $\mathbf{\Delta}^{op}$ & Morphism $X_n \rightarrow X_m$ & Map $\Delta^m \rightarrow \Delta^n$ \\ \hline
		$\phi$ & $\phi^*$ & $\phi^*$ & $\phi_*$ \\ \hline
	
	\end{tabular}
\end{center}
\begin{center}
	\begin{tabular}{|c|c|c|}
		\hline
		Morphism in $\mathbf{\Delta}^{op}$ & Morphism $X_n \rightarrow X_m$ & Map $\Delta^m \rightarrow \Delta^n$ \\ \hline
		$\phi$ & $\phi_*$ & $\phi^*$ \\ \hline
	\end{tabular}
\end{center}
\begin{center}
	\begin{tabular}{|c|c|c|c|}
		\hline
		Automorphism in $\mathbf{\Delta G}$ & Action on $Hom \in \mathbf{\Delta}$ & Action on $Hom \in \mathbf{\Delta}^{op}$ & Action on $\Delta^n$ \\ \hline
		$g$ & $g_*$ &  $g^*$ & $g^*$  \\ \hline
	\end{tabular}
\end{center}
\begin{center}
	\begin{tabular}{|c|c|c|}
		\hline
		Automorphism in $\mathbf{\Delta G}^{op}$ & Automorphism $X_n \rightarrow X_n$ \\ \hline
		$g^*$ & $g^*$   \\ \hline

	\end{tabular}
\end{center}
This notation agrees with the standard convention of using subscripts for covariant operations and superscripts for contravariant operations.
In this notation, we give the relations dual to \ref{Com equaties}. (All compositions here are taken in $\mathbf{\Delta G}^{op}$.)
\begin{Lemma} \label{duality identities}
	\par
	1)$(\phi \circ \phi')_*(g) = \phi_*(\phi'_*(g))$,
	\par
	2)$(g \circ g')^*(\phi) = g'^*(g^*(\phi))$,
	\par
	3)$g^*(\phi \circ \phi') = (\phi'_*(g))^*(\phi) \circ g^*(\phi')$,
	\par
	4)$\phi_*(g \circ g') = \phi_*(g) \circ (g^*(\phi))_*(g')$,
	\par
	5)$(id_n)_*(g) = g$ and $\phi_*(1_n) = 1_m$,
	\par
	6)$(1_n)^* \phi = \phi $ and $g^*(id_n) = id_n$.
\end{Lemma}

\begin{Definition}
	Let $X$ be a simplicial set. Define the $\mathbf{G}_*$-set $\mathbf{G}_* \times_t X$ as follows:
	\begin{equation*}
		(\mathbf{G}_* \times_t X)_n  = G_n \times X_n,
	\end{equation*}
	\begin{equation*}
		(\alpha)_*(g,x) = ((\alpha)_*(g), g^*(\alpha)_*(x)),\alpha \in \mathbf{\Delta}^{op}
	\end{equation*}
	\begin{equation*}
		h^*(g,x) = (hg,x),
	\end{equation*}
	\begin{equation*}
		h,g \in G_n, x \in X_n.
	\end{equation*}
	Note that, if we consider the morphism $\phi \in \mathbf{\Delta}$ rather than $\alpha \in \mathbf{\Delta}^{op}$, the second relation takes the form:
	\begin{equation*}
		(\phi)^*(g,x) = ((\phi^*)(g) , g_*(\phi)^*(x)).
	\end{equation*}
\end{Definition}

\begin{Lemma}\label{adj}
	1) $\mathbf{G}_* \times_t X$ is a $\mathbf{G}_*$-set,
	\par
	2) If $X$ is a $\mathbf{G}_*$-set, then the map $ev: \mathbf{G}_* \times_t X \rightarrow X$, $ev(g,x) = g^*(x)$, is a morphism of $\mathbf{G}_*$-sets,
	\par
	3)$\mathbf{G}_* \times_t X$ is left adjoint to the forgetful functor from $\mathbf{G}_*$-sets to simplicial sets.
\end{Lemma}
The proof can be found in \cite[p.~226; $F(X)$ denotes $\mathbf{G}_* \times_t X$] {Cyclic_homology}.

\subsubsection*{Geometric realization}
The geometric realization of a $\mathbf{G}_*$-set $X$ means the geometric realization of $\overline{X}$, the simplicial set $X$ obtained by forgetting its $\mathbf{G}_*$-structure.
\begin{Theorem}\label{action} \cite[Theorem 5.3]{CROSSED_SIMPLICIAL_GROUPS_AND_THEIR_ASSOCIATED_HOMOLOGY}
	There is a canonical homeomorphism, functorial in $X$:
	\begin{equation}\label{Realization}
		|\mathbf{G}_*| \times |X| \xlongrightarrow{\psi} |\mathbf{G}_* \times_t X|,
	\end{equation}
	such that, if we take $\mathbf{G}_*$ for $X$, the composite
	\begin{equation}
		|\mathbf{G}_*| \times |\mathbf{G}_*| \xlongrightarrow{\psi} |\mathbf{G}_* \times_t \mathbf{G}_*| \xlongrightarrow{ev} |\mathbf{G}_*|
	\end{equation}\label{group_structure}
	defines a topological group structure on $|\mathbf{G}_*|$.
	For every $\mathbf{G}_*$-set $X$, the composite
	\begin{equation}
		|\mathbf{G}_*| \times |X| \xlongrightarrow{\psi} |\mathbf{G}_* \times_t X| \xlongrightarrow{ev} |X|
	\end{equation}
	defines a left action of the topological group $|\mathbf{G}_*|$ on $|X|$.
\end{Theorem}

\begingroup

  \let\newpage\relax
  \section{Combinatorial models for classifying spaces of low-dimen\-sional Lie groups}\label{Triang}
\label{sec:Chapter2} \index{Chapter2}

The general theory of crossed simplicial groups implies that, for every $\mathbf{G}_*$-set $X$, the topological group $|\mathbf{G}_*|$ acts on $|X|$ from the left. It turns out that, given a monomorphism of crossed simplicial groups $\iota:\mathbf{T}_*\hookrightarrow\mathbf{G}_*$, one can regard $\mathbf{G}_*$ as a $\mathbf{T}_*$-set, and there is an explicit combinatorial description of the orbit space of this action. This is the subject of the following section.
\subsection{Crossed action, right orbits, and the general classification theorem}

Let $\mathbf{G}_*$ be a crossed simplicial group and $\mathbf{\Delta G}$ the corresponding category. Consider the representable functors
\begin{equation*}
    \mathbf{\Delta}[n]=Hom_{\mathbf{\Delta}}(-,[n]), \qquad
    \mathbf{\Delta G}[n]=Hom_{\mathbf{\Delta G}}(-,[n]).
\end{equation*}
The subsequent constructions will use the contravariant Yoneda lemma.

\begin{Lemma}\label{representable_twisted}
    There is a natural isomorphism $\mathbf{\Delta G}[n]\cong\mathbf{G}_*\times_t\mathbf{\Delta}[n]$.
\end{Lemma}
\begin{Proof*}
    Every morphism $u:[m]\to[n]$ in $\mathbf{\Delta G}$ can be written uniquely as $u=\phi\circ g$, where $\phi\in Hom_{\mathbf{\Delta}}([m],[n])$ and $g\in G_m^{op}$. Therefore, the maps
    \begin{equation*}
        B_m(u)=(g,\phi), \qquad A_m(g,\phi)=\phi\circ g
    \end{equation*}
    are mutually inverse. Here the same group element is denoted by $g$ both in $G_m$ and in $G_m^{op}$; composition of automorphisms in $\mathbf{\Delta G}$ is opposite to group multiplication.

    Let us check naturality. For $\alpha:[k]\to[m]$ in $\mathbf{\Delta}$, we have
    \begin{equation*}
        u\circ\alpha
        =\phi\circ g_*(\alpha)\circ\alpha^*(g).
    \end{equation*}
    Consequently,
    \begin{equation*}
        B_k(u\circ\alpha)
        =\bigl(\alpha^*(g),\phi\circ g_*(\alpha)\bigr)
        =\alpha^*B_m(u),
    \end{equation*}
    where the last equality is the definition of the operators of the twisted product.
    For an automorphism $h\in G_m^{op}$, we obtain
    \begin{equation*}
        B_m(u\circ h)=(hg,\phi)=h^*B_m(u).
    \end{equation*}
    Every morphism in $\mathbf{\Delta G}$ is a composite of a morphism in $\mathbf{\Delta}$ and an automorphism. Hence $A$ and $B$ are natural with respect to all morphisms in $\mathbf{\Delta G}$, proving the statement.
\end{Proof*}

By the contravariant Yoneda lemma, for every $\mathbf{G}_*$-set $X$ there is a bijection $Nat(\mathbf{\Delta G}[n],X)\cong X_n$. The transformation
$\mathbf{y}_{\Delta G}(x_n):\mathbf{G}_*\times_t\mathbf{\Delta}[n]\to X$
is given by $(g,\phi)\mapsto g^*(\phi^*(x_n))$.
For every $\mathbf{G}_*$-set $Y$, the group $|\mathbf{G}_*|$ acts on $|Y|$ from the left. The orbit of a point $a\in|Y|$ lying in a simplex $y_n\in Y_n$ is contained in the image of the map $|\mathbf{y}_{\Delta G}(y_n)|$, which is called the left crossed orbit of $y_n$ \cite{mnëv2024kz2circularpermutations}.

Left crossed orbits do not directly define a simplicial equivalence relation. To construct a simplicial quotient, we consider right orbits.

In each group $G_n$, define the map
\begin{equation*}
    \gamma:G_n\to G_n, \qquad \gamma(g)=g^{-1}.
\end{equation*}
In general, this map is not simplicial. Here and below, the product $gh$ means multiplication in $G_n$, rather than composition in $G_n^{op}$. Rewriting relation 4 of Lemma \ref{Com equaties} in group notation, we obtain
\begin{equation*}
    \phi^*(gh)=\phi^*(g)\,(g_*\phi)^*(h).
\end{equation*}
Applying it to $gg^{-1}=1$, we find
\begin{equation*}
    \gamma(\phi^*(g))=(g_*\phi)^*(\gamma(g)).
\end{equation*}
In the dual notation, this equality takes the form
\begin{equation}\label{gamma_relations}
    \gamma(\alpha_*g)=(g^*\alpha)_*\gamma(g), \qquad
    \gamma(gh)=\gamma(h)\gamma(g).
\end{equation}
Denote by $\pi(g)$ the permutation of vertices corresponding to $g$ (by \cite[Proposition 1.7]{CROSSED_SIMPLICIAL_GROUPS_AND_THEIR_ASSOCIATED_HOMOLOGY}, every crossed simplicial group has a family of homomorphisms $G_n \rightarrow S_{n+1}$. The permutation corresponding to $g$ means its image under this homomorphism. On the other hand, in what follows we will mainly consider the crossed simplicial group $\left\{H_{n+1}\right\}_{n \geq 0}$, $H_{n+1} \simeq S_{n+1} \ltimes \mathbb{Z}_2^{n+1} $, and its subgroups. In this case, the permutation component in the semidirect product is meant). The face and degeneracy operators are given by
$g^*d_i=d_{\pi(g)^{-1}(i)}$ and $g^*s_i=s_{\pi(g)^{-1}(i)}$.
Then
\begin{equation*}
    \gamma(d_i g)=d_{\pi(g)^{-1}(i)}\gamma(g), \qquad
    \gamma(s_i g)=s_{\pi(g)^{-1}(i)}\gamma(g).
\end{equation*}

Let $a:X\to\mathbf{G}_*$ be a simplicial map. Define new operators on the same sets of simplices:
\begin{equation*}
    (X^{\gamma_a})_n=X_n, \qquad
    \tilde{\alpha}(x)=\bigl((\gamma(a(x)))^*\alpha\bigr)_*x,
    \quad \alpha\in\mathbf{\Delta}^{op}.
\end{equation*}
Here $\alpha_*$ denotes the simplicial operator for $X$, while $\tilde{\alpha}$ denotes the corresponding operator for $X^{\gamma_a}$.

\begin{Lemma}\label{lemma_reoriented_simplicial}
    $X^{\gamma_a}$ is a simplicial set, and $|X^{\gamma_a}|$ is canonically homeomorphic to $|X|$.
\end{Lemma}
\begin{Proof*}
    Let us check the functoriality of the new operators. Set
    \begin{equation*}
        q=\tilde{\beta}(x)=((\gamma(a(x)))^*\beta)_*x.
    \end{equation*}
    The simpliciality of $a$ and formula \eqref{gamma_relations} imply
    \begin{equation*}
        \gamma(a(q))
        =\bigl((a(x))^*((\gamma(a(x)))^*\beta)\bigr)_*\gamma(a(x))
        =\beta_*\gamma(a(x)).
    \end{equation*}
    Thus, using relation 3 of Lemma \ref{duality identities}, we obtain
    \begin{align*}
        \tilde{\alpha}(\tilde{\beta}(x))
        &=\bigl((\beta_*\gamma(a(x)))^*\alpha\bigr)_*
          \bigl((\gamma(a(x)))^*\beta\bigr)_*x\\
        &=\bigl((\gamma(a(x)))^*(\alpha\circ\beta)\bigr)_*x
          =\widetilde{\alpha\circ\beta}(x).
    \end{align*}
    The identity morphism acts as the identity by relation 6 of the same lemma.

    Let $P_g:\Delta^n\to\Delta^n$ be the affine permutation of vertices $i\mapsto\pi(g)(i)$. Consider the continuous map
    \begin{equation*}
        \widehat I:\bigsqcup_{n\geq0}X_n\times\Delta^n\longrightarrow|X|,
        \qquad
        \widehat I(x,u)=[x,P_{a(x)}u].
    \end{equation*}
    Let us check that it is well-defined on the equivalence classes defining $|X^{\gamma_a}|$. Set $j=\pi(a(x))(i)$. Then
    \begin{equation*}
        \widetilde d_i x=d_jx,
        \qquad
        P_{a(x)}\circ\delta_i
        =\delta_j\circ P_{a(\widetilde d_i x)}.
    \end{equation*}
    Consequently, for $u\in\Delta^{n-1}$,
    \begin{align*}
        \widehat I(x,\delta_i u)
        &=[x,P_{a(x)}\delta_i u]\\
        &=[x,\delta_jP_{a(\widetilde d_i x)}u]\\
        &=[d_jx,P_{a(\widetilde d_i x)}u]\\
        &=\widehat I(\widetilde d_i x,u).
    \end{align*}
    Similarly, for degeneracies we have
    \begin{equation*}
        \widetilde s_i x=s_jx,
        \qquad
        P_{a(x)}\circ\sigma_i
        =\sigma_j\circ P_{a(\widetilde s_i x)}.
    \end{equation*}
    Thus, for $v\in\Delta^{n+1}$,
    \begin{align*}
        \widehat I(\widetilde s_i x,v)
        &=[s_jx,P_{a(\widetilde s_i x)}v]\\
        &=[x,\sigma_jP_{a(\widetilde s_i x)}v]\\
        &=[x,P_{a(x)}\sigma_i v]\\
        &=\widehat I(x,\sigma_i v).
    \end{align*}
    The equalities for the permutations of vertices used above follow from the crossed identities. Hence $\widehat I$ induces a continuous map
    \begin{equation*}
        I:|X^{\gamma_a}|\longrightarrow|X|,
        \qquad
        I([x,u])=[x,P_{a(x)}u].
    \end{equation*}
    The inverse map is given by
    \begin{equation*}
        J([x,v])=[x,P_{a(x)}^{-1}v].
    \end{equation*}
    Its well-definedness follows from the same equalities for the permutations of vertices. It is immediate that $J\circ I=\mathrm{id}$ and $I\circ J=\mathrm{id}$.
\end{Proof*}

Now let $\iota:\mathbf{T}_*\hookrightarrow\mathbf{G}_*$ be a monomorphism of crossed simplicial groups. A morphism of such groups is a functor $\mathbf{\Delta T}\to\mathbf{\Delta G}$ that is the identity on $\mathbf{\Delta}$; it defines homomorphisms $\iota_n:T_n\to G_n$ compatible with the crossed structure. A monomorphism in this category is equivalent to the injectivity of all $\iota_n$. We identify $T_n$ with a subgroup of $G_n$.

For $\alpha:[n]\to[m]$ in $\mathbf{\Delta}^{op}$ and $t\in T_n$, we have
\begin{equation*}
    \alpha_*(gt)=\alpha_*(g)\,(g^*\alpha)_*(t)
        \in \alpha_*(g)T_m.
\end{equation*}
Consequently, the operators $\alpha_*(gT_n)=\alpha_*(g)T_m$ define a simplicial set $\mathbf{G}_*/\mathbf{T}_*$, and the projection $q:\mathbf{G}_*\to\mathbf{G}_*/\mathbf{T}_*$ is simplicial.

For $g\in G_n$, define $E(\circlearrowright g)$ by the formulas
\begin{equation}\label{def_E_orbit}
    \begin{aligned}
        E(\circlearrowright g)_m
            &=\{(\alpha,\alpha_*g\cdot t)\mid
                \alpha\in Hom_{\mathbf{\Delta}^{op}}([n],[m]),\ t\in T_m\},\\
        d_i(\alpha,p)&=(d_i\circ\alpha,d_i p),\\
        s_i(\alpha,p)&=(s_i\circ\alpha,s_i p).
    \end{aligned}
\end{equation}
This set depends only on the coset $gT_n$. If $g'=gt_0$, then
$\alpha_*g'=\alpha_*g\,(g^*\alpha)_*t_0$, where $(g^*\alpha)_*t_0\in T_m$, and hence
$\alpha_*g'T_m=\alpha_*gT_m$ for every $\alpha$.
The projections $q_1(\alpha,p)=\alpha$ and $q_2(\alpha,p)=p$ are simplicial maps into $\mathbf{\Delta}[n]$ and $\mathbf{G}_*$, respectively.

\begin{Lemma}\label{lemma_pullback_gamma}
    Let $g_n\in G_n$.
    \begin{enumerate}
        \item The following square, constructed from the Yoneda simplex $\mathbf{y}_{\Delta}(g_nT_n)$, is a pullback square:
        \[
        \begin{tikzcd}
            E(\circlearrowright g_n) \arrow[r,"q_2"] \arrow[d,"q_1"']
                & \mathbf{G}_* \arrow[d,"q"]\\
            \mathbf{\Delta}[n] \arrow[r,"\mathbf{y}_{\Delta}(g_nT_n)"']
                & \mathbf{G}_*/\mathbf{T}_* .
        \end{tikzcd}
        \]
        \item Let $a=\mathbf{y}_{\Delta T}(g_n):
        \mathbf{T}_*\times_t\mathbf{\Delta}[n]\to\mathbf{G}_*$.
        Then there is a simplicial isomorphism
        \begin{equation*}
            J:(\mathbf{T}_*\times_t\mathbf{\Delta}[n])^{\gamma_a}
                \longrightarrow E(\circlearrowright g_n^{-1}),
        \end{equation*}
        such that $q_2\circ J=\gamma\circ a$.
    \end{enumerate}
\end{Lemma}
\begin{Proof*}
    1) Pullbacks in the category of simplicial sets are computed degreewise. A pair $(\alpha,p)\in\mathbf{\Delta}[n]_m\times G_m$ belongs to the pullback if and only if
    \begin{equation*}
        pT_m=\mathbf{y}_{\Delta}(g_nT_n)(\alpha)=\alpha_*g_nT_m,
    \end{equation*}
    that is, $p=\alpha_*g_n\cdot t$ for some $t\in T_m$. This is precisely formula \eqref{def_E_orbit}. The operators and projections also agree.

    2) For $x=(h,\alpha)$, where $h\in T_m$ and $\alpha:[n]\to[m]$ in $\mathbf{\Delta}^{op}$, we have $a(x)=h\,\alpha_*g_n$. Define
    \begin{equation*}
        J(h,\alpha)
        =\bigl(g_n^*\alpha,(h\,\alpha_*g_n)^{-1}\bigr)
        =\bigl(g_n^*\alpha,(g_n^*\alpha)_*g_n^{-1}\cdot h^{-1}\bigr).
    \end{equation*}
    Formula \eqref{gamma_relations} shows that the image belongs to $E(\circlearrowright g_n^{-1})$. The action of $g_n^*$ permutes the arrows $\alpha$, and inversion permutes the elements of $T_m$, so $J$ is bijective degreewise.

    Let us check compatibility with the operators. Let $\beta:[m]\to[k]$ be in $\mathbf{\Delta}^{op}$, and let $u=\alpha_*g_n$. In the reoriented product, the operator $\tilde\beta$ is applied as the old operator $\delta=((hu)^{-1})^*\beta$. If $\tilde\beta(x)=(h',\alpha')$, then
    \begin{equation*}
        \alpha'=(h^*\delta)\circ\alpha=(u^{-1})^*\beta\circ\alpha.
    \end{equation*}
    By relation 3 of Lemma \ref{duality identities},
    \begin{equation*}
        g_n^*\alpha'
            =u^*((u^{-1})^*\beta)\circ g_n^*\alpha
            =\beta\circ g_n^*\alpha.
    \end{equation*}
    The second component satisfies $\gamma(a(\tilde\beta(x)))=\beta_*(\gamma(a(x)))$ by the proof of Lemma \ref{lemma_reoriented_simplicial}. Consequently, $J(\tilde\beta(x))=\beta_*J(x)$. The equality $q_2\circ J=\gamma\circ a$ follows from the definition of $J$.
\end{Proof*}

\begin{Theorem}\label{general_coset_classifying_thm}
    Let $\iota:\mathbf{T}_*\hookrightarrow\mathbf{G}_*$ be a monomorphism of crossed simplicial groups, let $|\mathbf{G}_*|$ be contractible, and let $|\mathbf{T}_*|$ be a Lie group. Then:
    \begin{enumerate}
        \item The right cosets form a simplicial set with the following operators:
        \begin{equation*}
            \begin{aligned}
                d_i(gT_n)&=d_i(g)T_{n-1},\\
                s_j(gT_n)&=s_j(g)T_{n+1}.
            \end{aligned}
        \end{equation*}
        The canonical projection $q:\mathbf{G}_*\to\mathbf{G}_*/\mathbf{T}_*$ is simplicial.
        \item The realization of the quotient is a classifying space for the group $|\mathbf{T}_*|$. The realization of $q$ defines a universal principal bundle
        \begin{equation*}
            |\mathbf{T}_*|\longrightarrow|\mathbf{G}_*|
                \xrightarrow{|q|}|\mathbf{G}_*/\mathbf{T}_*|.
        \end{equation*}
        Its total space is contractible, and its fiber is the group $|\mathbf{T}_*|$. In particular,
        \begin{equation*}
            |\mathbf{G}_*/\mathbf{T}_*|\simeq B(|\mathbf{T}_*|).
        \end{equation*}
    \end{enumerate}
\end{Theorem}
\begin{Proof*}
    1) The independence of the operators from the choice of representative was proved above. The simplicial identities are inherited from $\mathbf{G}_*$.

    2) By Theorem \ref{action}, $|\mathbf{G}_*|$ is a topological group and $|\mathbf{T}_*|$ is its subgroup. Right multiplication by this subgroup is free: $ut=u$ implies $t=1$.

    Let us explain how the simplicial projection $q$ is related to this action. Its pullback over the simplex $g_nT_n$ is $E(\circlearrowright g_n)$, by Lemma \ref{lemma_pullback_gamma}. The second part of that lemma and Lemma \ref{lemma_reoriented_simplicial} identify its realization with the realization of the twisted product $\mathbf{T}_*\times_t\mathbf{\Delta}[n]$. By Theorem \ref{action}, the latter space is homeomorphic to $|\mathbf{T}_*|\times\Delta^n$. Inversion takes left crossed orbits to right orbits, and the permutations of barycentric coordinates in Lemma \ref{lemma_reoriented_simplicial} make these identifications compatible with faces and degeneracies.

    In particular, inversion on the realization has the form
    \begin{equation*}
        [g,u]\longmapsto[g^{-1},P_g^{-1}u].
    \end{equation*}
    This is inversion in the topological group $|\mathbf{G}_*|$ (see the proof of Theorem~5.3 in \cite{CROSSED_SIMPLICIAL_GROUPS_AND_THEIR_ASSOCIATED_HOMOLOGY} and \cite[Section~3.5]{mnëv2024kz2circularpermutations}). Hence the fibers of $|q|$ are right $|\mathbf{T}_*|$-orbits. Realization preserves colimits, and the compatible simplicial relation of right orbits is realized as the corresponding topological relation. Thus
    \begin{equation*}
        |\mathbf{G}_*/\mathbf{T}_*|
            \cong|\mathbf{G}_*|/|\mathbf{T}_*|.
    \end{equation*}
    Finally, a principal bundle over a CW complex with contractible total space is universal. We therefore obtain the chain:
    \begin{equation*}
    	|\mathbf{G}_*/\mathbf{T}_*|
    	\cong|\mathbf{G}_*|/|\mathbf{T}_*| \sim B(|\mathbf{T_*}|)
    \end{equation*}
\end{Proof*}

\subsection{Families of crossed simplicial groups and their classification}

Theorem \ref{general_coset_classifying_thm} applies to monomorphisms of crossed simplicial groups with a contractible ambient group. To construct specific models, we use the classification in \cite{CROSSED_SIMPLICIAL_GROUPS_AND_THEIR_ASSOCIATED_HOMOLOGY}.

\begin{Definition}\cite[Section~3.1]{CROSSED_SIMPLICIAL_GROUPS_AND_THEIR_ASSOCIATED_HOMOLOGY}
    The symmetric crossed simplicial group $\mathbf{S}_*$ consists of the groups $S_{n+1}$, and the hyperoctahedral crossed simplicial group $\mathbf{H}_*$ consists of the groups (with permutations acting on the first factor)
    \begin{equation*}
        H_{n+1}=(\mathbb{Z}/2)^{n+1}\rtimes S_{n+1},\qquad n\geq0.
    \end{equation*}
    We write the elements of $H_{n+1}$ as
    \begin{equation*}
        g=[(\sigma(0),\ldots,\sigma(n)),(t_0,\ldots,t_n)],
        \qquad \sigma\in S_{n+1},\quad t_i=\pm1.
    \end{equation*}
    The sign $t_i$ is assigned to the arrow $i\mapsto\sigma(i)$. Multiplication corresponds to composition of signed permutations: if $h=[(\rho(0),\ldots,\rho(n)),(u_0,\ldots,u_n)]$, then
    \begin{equation*}
        gh=[(\sigma(\rho(0)),\ldots,\sigma(\rho(n))),
             (u_0t_{\rho(0)},\ldots,u_nt_{\rho(n)})].
    \end{equation*}
    The crossed simplicial structure is defined by the following construction of the category $\mathbf{\Delta H}$; its restriction to permutations with all signs equal to $+1$ defines $\mathbf{\Delta S}$.
\end{Definition}

As in \cite[Section~3.1]{CROSSED_SIMPLICIAL_GROUPS_AND_THEIR_ASSOCIATED_HOMOLOGY}, an element $g$ can be represented by a diagram of arrows labelled $+1$ and $-1$.
\begin{figure}[h!]
    \centering
    \includegraphics[width=0.65\textwidth]{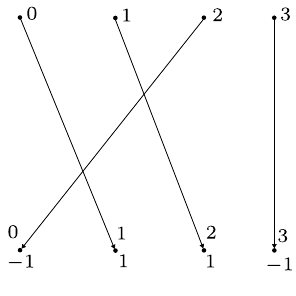}
    \caption{The labelled diagram of the element $[(1,2,0,3),(-1,1,1,-1)]\in H_4$.}
\end{figure}

Let $\phi:[m]\to[n]$ be a nondecreasing map. Define $g_*(\phi)$ as the unique nondecreasing map $[m]\to[n]$ such that
\begin{equation*}
    \#(g_*(\phi))^{-1}(j)=\#\phi^{-1}(\sigma(j)),\qquad 0\leq j\leq n.
\end{equation*}
Define $\phi^*(g)\in H_{m+1}$ by mapping the block $(g_*(\phi))^{-1}(j)$ onto the block $\phi^{-1}(\sigma(j))$, preserving the order when $t_j=+1$ and reversing it when $t_j=-1$. Assign the sign $t_j$ to every arrow of this block. Empty blocks contribute no arrows.
\begin{figure}[h!]
    \centering
    \includegraphics[width=0.75\textwidth]{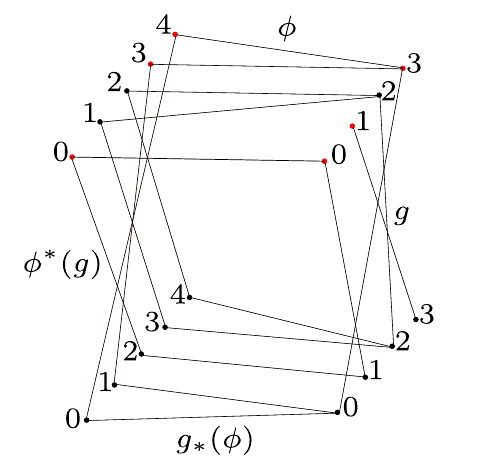}
    \caption{Construction of the operators $g_*$ and $\phi^*$; the black and red labels denote the signs $+1$ and $-1$.}
\end{figure}

Let us check that this construction defines a crossed simplicial group. The objects of $\mathbf{\Delta H}$ are the ordered sets $[n]$. A morphism $[m]\to[n]$ is a pair $(g,\phi)$, where $g\in H_{m+1}$ and $\phi:[m]\to[n]$ belongs to $\mathbf{\Delta}$. For two successive morphisms, composition is given by
\begin{equation*}
    (h,\psi)\circ(g,\phi)
        =\bigl(g\,\phi^*(h),\ \psi\circ h_*(\phi)\bigr).
\end{equation*}
Group multiplication is used in the first component. Thus, composition of the automorphisms $(g,id)$ is opposite to multiplication in $H_{m+1}$.

The operators described above satisfy the relations of Lemma \ref{Com equaties}. If all signs are equal to $+1$, this construction is closed under the operators and composition and gives the symmetric crossed simplicial group.\cite{CROSSED_SIMPLICIAL_GROUPS_AND_THEIR_ASSOCIATED_HOMOLOGY}

With these conventions, the operator $d_i:H_{n+1}\to H_n$ removes the value $i$ from the permutation word together with its sign, and then decreases all values greater than $i$ by one. The operator $s_i:H_{n+1}\to H_{n+2}$ replaces the value $i$ by the pair $(i,i+1)$ when the sign is positive and by the pair $(i+1,i)$ when it is negative; both new arrows receive the original sign, and all other values greater than $i$ are increased by one. In particular, the crossed identities take the form
\begin{equation*}
    d_i(gh)=d_i(g)\,d_{\sigma^{-1}(i)}(h),\qquad
    s_i(gh)=s_i(g)\,s_{\sigma^{-1}(i)}(h).
\end{equation*}
Here the index $\sigma^{-1}(i)$ corresponds to the usual composition of permutations. If multiplication is defined in the opposite order, the index formula also changes.

Both realizations are contractible:

\begin{Lemma}\label{lemma_S_H_contractible}\cite[Section~1.5, Example 6, p.~62]{CROSSED_SIMPLICIAL_GROUPS_AND_THEIR_ASSOCIATED_HOMOLOGY}
    \begin{equation}
        |\mathbf{S}_*|\sim pt,\qquad|\mathbf{H}_*|\sim pt.
    \end{equation}
\end{Lemma}

\begin{Theorem}\label{thm_classification_subgroups}\cite[Proposition 3.4, Proposition 3.5, Theorem 3.6, pp.~68--69]{CROSSED_SIMPLICIAL_GROUPS_AND_THEIR_ASSOCIATED_HOMOLOGY}
    Every crossed simplicial subgroup of $\mathbf{H}_*$ belongs to one of the following families:
    \begin{equation*}
        \{1\},\quad\mathbf{C}_*,\quad\mathbf{S}_*,\quad\mathbf{Z}_2,\quad
        \mathbf{D}_*,\quad\mathbb{Z}/2\times\mathbf{S}_*,\quad\mathbf{H}_*.
    \end{equation*}
    Set
    \begin{equation*}
        \tau_{n+1}=[(1,2,\ldots,n,0),(1,1,\ldots,1)],\qquad
        \omega_{n+1}=[(n,n-1,\ldots,0),(-1,-1,\ldots,-1)].
    \end{equation*}
    Then $\mathbf{C}_*$ consists of the subgroups $\langle\tau_{n+1}\rangle$, the family $\mathbf{Z}_2$ consists of the subgroups $\langle\omega_{n+1}\rangle$, and $\mathbf{D}_*$ consists of the dihedral subgroups
    $D_{n+1}=\langle\tau_{n+1},\omega_{n+1}\rangle$ of order $2(n+1)$.
\end{Theorem}

\subsection{Geometric applications of the general theorem}

Using Theorem \ref{general_coset_classifying_thm} and the classification of subgroups, we consider three fundamental geometric applications.

\subsubsection{1. The zero-dimensional case: the classifying space of \texorpdfstring{$\mathbb{Z}/2$}{Z/2} and a model for \texorpdfstring{$\mathbb{R}P^\infty$}{RP infinity}}

The first application of Theorem \ref{general_coset_classifying_thm} is the simplest nontrivial topological group, the zero-dimensional discrete Lie group $\mathbb{Z}/2$.

By \cite[Section~1.5, Example 2, pp.~59--60; Proposition 3.4, p.~68]{CROSSED_SIMPLICIAL_GROUPS_AND_THEIR_ASSOCIATED_HOMOLOGY}, there is a crossed simplicial group $\mathbf{Z}_2 = \{\mathbb{Z}/2\}_*$ with two elements in each degree $n$: $\mathbf{Z}_{2, n} = \{1, y_{n+1}\}$. The action of the simplicial cofaces and codegeneracies is given by the relations:
\begin{equation}
	y_{n+1} \cdot \delta_i = \delta_{n-i} \cdot y_n, \qquad y_{n+1} \cdot \sigma_i = \sigma_{n-i} \cdot y_{n+2}.
\end{equation}
The geometric realization of this crossed simplicial group is discrete: $|\mathbf{Z}_2| \cong \mathbb{Z}/2$.

By Theorem \ref{thm_classification_subgroups}, the group $\mathbf{Z}_2$ embeds canonically as a crossed simplicial subgroup of the hyperoctahedral group $\mathbf{H}_*$: the generator $y_{n+1}$ maps to the antipodal involution that reverses the entire order and all signs:
\begin{equation}
	\iota(y_{n+1}) = \omega_{n+1} = [(n,n-1,\ldots,0),(-1,-1,\ldots,-1)] \in H_{n+1}.
\end{equation}
Since $|\mathbf{H}_*| \sim pt$ is contractible (Lemma \ref{lemma_S_H_contractible}), applying Theorem \ref{general_coset_classifying_thm} to the monomorphism $\mathbf{Z}_2 \hookrightarrow \mathbf{H}_*$ gives:
\begin{equation}
	|\mathbf{H}_* / \mathbf{Z}_2| \simeq B(\mathbb{Z}/2) \simeq \mathbb{R}P^\infty = K(\mathbb{Z}/2, 1).
\end{equation}

\subsubsection{The classifying space \texorpdfstring{$BU(1)$}{BU(1)}}

Consider the monomorphism $\mathbf{C}_*\hookrightarrow\mathbf{S}_*$, where $C_{n+1}=\langle\tau_{n+1}\rangle$ is the cyclic subgroup of $S_{n+1}$. The simplicial set $\mathbf{C}_*$ has one nondegenerate simplex in each of the dimensions $0$ and $1$. Its geometric realization is a circle, and the multiplication in Theorem \ref{action} gives it the group structure of $U(1)$:
\begin{equation*}
    |\mathbf{C}_*|\cong U(1).
\end{equation*}
Since $|\mathbf{S}_*|$ is contractible, Theorem \ref{general_coset_classifying_thm} gives
\begin{equation*}
    |\mathbf{SC}|=|\mathbf{S}_*/\mathbf{C}_*|\simeq BU(1)\simeq K(\mathbb{Z},2).
\end{equation*}
Here $SC_n=S_{n+1}/C_{n+1}$ is the set of circular permutations of $n+1$ elements. This model was considered in the works of N.~Mn\"ev \cite{mnëv2019minimaltriangulationscirclebundles,mnëv2024kz2circularpermutations}. The number of its $n$-simplices is
\begin{equation*}
    \#SC_n=\frac{(n+1)!}{n+1}=n!.
\end{equation*}

The homotopy equivalence $|\mathbf{SC}|\simeq K(\mathbb{Z},2)$ implies
\begin{equation*}
    H^1(\mathbf{SC};\mathbb{Z})=0,\qquad
    H^2(\mathbf{SC};\mathbb{Z})\cong\mathbb{Z}.
\end{equation*}
A generator of the second group is represented by the integral binary Chern cocycle $c_{01}$ from \cite{mnëv2019minimaltriangulationscirclebundles}, which takes the values
\begin{equation*}
    c_{01}([(0,1,2)]_{\circlearrowright})=0,\qquad
    c_{01}([(2,1,0)]_{\circlearrowright})=1.
\end{equation*}
Here the word ``binary'' means that the values of the cocycle lie in $\{0,1\}\subset\mathbb{Z}$; the cohomology coefficients remain integral. Its class $[c_{01}]=c_1$ is a generator of $H^2(\mathbf{SC};\mathbb{Z})$, and the reduction of this cocycle modulo $2$ will be used in the comparison with $w_2$.

\subsubsection{3. The one-dimensional nonabelian case: the classifying space \texorpdfstring{$BO(2)$}{BO(2)}}

The third application of Theorem \ref{general_coset_classifying_thm}, central to this paper, is the one-dimensional nonabelian disconnected Lie group $O(2)$.

Here the ambient group is the hyperoctahedral group $\mathbf{H}_*$, and the embedded subgroup is the dihedral crossed simplicial group $\mathbf{D}_* \subset \mathbf{H}_*$. $|\mathbf{D}| \simeq O(2)$\cite[Section~1.5, Example 5, p.~60]{CROSSED_SIMPLICIAL_GROUPS_AND_THEIR_ASSOCIATED_HOMOLOGY}.

\begin{figure}[h!]
	\centering
	\includegraphics{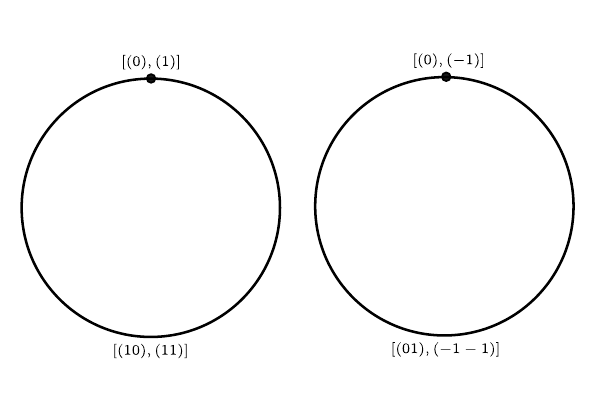}
	\caption{Geometric realization and triangulation of $|\mathbf{D}_*|$}
\end{figure}

Since $|\mathbf{H}_*| \sim pt$ is contractible (Lemma \ref{lemma_S_H_contractible}), applying Theorem \ref{general_coset_classifying_thm} to the monomorphism $\mathbf{D}_* \hookrightarrow \mathbf{H}_*$ gives:
\begin{equation}
	|\mathbf{HD}| = |\mathbf{H}_* / \mathbf{D}_*| \simeq B(O(2)) = BO(2).
\end{equation}
The number of $n$-simplices in the resulting triangulation of $BO(2)$ is:
\begin{equation*}
	|HD_n| = |H_{n+1} / D_{n+1}| = \frac{(n+1)! \cdot 2^{n+1}}{2(n+1)} = n! \cdot 2^n.
\end{equation*}

\subsection{Cohomology of \texorpdfstring{$\mathbf{HD}$}{HD} and characteristic classes}\label{sec_cohomology_HD}

Since $|\mathbf{HD}| \simeq BO(2)$, the cohomology ring $H^*(\mathbf{HD}, \mathbb{Z}_2)$ is isomorphic to a polynomial algebra on two generators:
\begin{equation*}
	H^*(\mathbf{HD}, \mathbb{Z}_2) \cong \mathbb{Z}_2[w_1, w_2], \qquad \deg w_1 = 1, \; \deg w_2 = 2.
\end{equation*}

Let us compute combinatorial cocycles representing these classes in the low dimensions of the simplicial set $\mathbf{HD}$.

Dimension 1. The set of 1-simplices $HD_1 = H_2 / D_2$ consists of just two elements:
\begin{equation*}
	\sigma_0 = \left [(01),(11)\right ]_\circlearrowright, \qquad \sigma_1 = \left [(01),(-11)\right ]_\circlearrowright.
\end{equation*}
The orbit $\sigma_0$ is degenerate, since $\sigma_0 = s_0([(0),(1)])$. The first Stiefel--Whitney class $w_1 \in H^1_\Delta(\mathbf{HD}, \mathbb{Z}_2)$, being nontrivial, must take a nonzero value on the only nondegenerate 1-simplex:
\begin{equation*}
	w_1(\left [(01),(11)\right]_{ \circlearrowright}) = 0, \qquad w_1(\left [(01),(-11)\right ]_{ \circlearrowright}) = 1.
\end{equation*}
A direct check shows that $\delta w_1 = 0$, so $w_1$ is indeed a 1-cocycle.

Dimension 2. The set of 2-simplices $HD_2 = H_3 / D_3$ contains $(3-1)! \cdot 2^{3-1} = 8$ elements. Each coset has a unique representative with the identity permutation $(012)$ and a sign vector $(t_0, t_1, t_2) \in \{\pm 1\}^3$:
\begin{align*}
	& \left [(012),(1,1,1)\right]_{\circlearrowright}, \quad \left [(012),(1,1,-1)\right]_{\circlearrowright}, \quad \left [(012),(1,-1,1)\right]_{\circlearrowright}, \quad \left [(012),(1,-1,-1)\right]_{\circlearrowright}, \\
	& \left [(012),(-1,1,1)\right]_{\circlearrowright}, \quad \left [(012),(-1,1,-1)\right]_{\circlearrowright}, \quad \left [(012),(-1,-1,1)\right]_{\circlearrowright}, \quad \left [(012),(-1,-1,-1)\right]_{\circlearrowright}.
\end{align*}
Applying the degeneracy operators $s_0, s_1: HD_1 \to HD_2$, we find that exactly three simplices are degenerate:
\begin{equation*}
    \begin{aligned}
        s_0(\sigma_0)=s_1(\sigma_0)&=\left[(012),(1,1,1)\right]_{\circlearrowright},\\
        s_0(\sigma_1)&=\left[(012),(1,1,-1)\right]_{\circlearrowright},\\
        s_1(\sigma_1)&=\left[(012),(-1,1,1)\right]_{\circlearrowright}.
    \end{aligned}
\end{equation*}

To find the 2-cocycles, we solve the system $\delta \varphi = 0$ over the field $\mathbb{F}_2$. The set of 3-simplices $HD_3 = H_4 / D_4$ consists of $(4-1)! \cdot 2^{4-1} = 48$ elements. For each 3-simplex $\sigma \in HD_3$, the cocycle condition gives a linear equation:
\begin{equation*}
	\varphi(d_0 \sigma) + \varphi(d_1 \sigma) + \varphi(d_2 \sigma) + \varphi(d_3 \sigma) \equiv 0 \pmod 2.
\end{equation*}
This system of linear equations can be solved computationally. The computed values are listed in the table:

\begin{table}[h!]
	\begin{center}
		\begin{tabular}{|l|c|c|c|}
			\hline
			2-simplex $\tau \in H_3/D_3$ & $w_1 \smile w_1$ & $w_2$ & $w_1 \smile w_1 + w_2$ \\ \hline
			$\left [(012),(1,1,1)\right]_{\circlearrowright}$ \textit{(degenerate)}    & 0 & 0 & 0 \\ \hline
			$\left [(012),(1,1,-1)\right]_{\circlearrowright}$ \textit{(degenerate)}   & 0 & 0 & 0 \\ \hline
			$\left [(012),(1,-1,1)\right]_{\circlearrowright}$                      & 1 & 1 & 0 \\ \hline
			$\left [(012),(1,-1,-1)\right]_{\circlearrowright}$                     & 0 & 1 & 1 \\ \hline
			$\left [(012),(-1,1,1)\right]_{\circlearrowright}$ \textit{(degenerate)}  & 0 & 0 & 0 \\ \hline
			$\left [(012),(-1,1,-1)\right]_{\circlearrowright}$                     & 1 & 0 & 1 \\ \hline
			$\left [(012),(-1,-1,1)\right]_{\circlearrowright}$                     & 0 & 1 & 1 \\ \hline
			$\left [(012),(-1,-1,-1)\right]_{\circlearrowright}$                    & 0 & 1 & 1 \\ \hline
		\end{tabular}
		\caption{Combinatorial formulas for characteristic classes in $H^2_\Delta(\mathbf{HD}, \mathbb{Z}_2)$}
	\end{center}
\end{table}

\begin{Remark}[The oriented case]
    The embedding $\iota:\mathbf{SC}\hookrightarrow\mathbf{HD}$ corresponds to the inclusion of $SO(2)\cong U(1)$ into $O(2)$. Thus
    \begin{equation*}
        \iota^*w_1=0,\qquad \iota^*w_2=c_1\bmod2.
    \end{equation*}
    These equalities can also be seen in the table: $w_2$ is $0$ on $[(012),(1,1,1)]_{\circlearrowright}$ and $1$ on
    $[(210),(1,1,1)]_{\circlearrowright}=[(012),(-1,-1,-1)]_{\circlearrowright}$.
    Hence the restriction of the cocycle $w_2$ is the reduction of the integral binary Chern cocycle $c_{01}$ modulo $2$.
\end{Remark}

\newpage

\endgroup
\section{Construction of the simplicial map \texorpdfstring{$\mathbf{B} \rightarrow \mathbf{HD}$}{B -> HD}}
\label{sec:Chapter3} \index{Chapter3}

The works of N.~Mn\"ev \cite{mnëv2019minimaltriangulationscirclebundles, mnëv2024kz2circularpermutations} developed a combinatorial classification theory for oriented simplicial circle bundles (with structure group $U(1) \cong S^1$). The central geometric tools of this theory were the notion of an oriented necklace and the explicit construction of a simplicial classifying map from the base, $\mathbf{B} \to \mathbf{SC} = \mathbf{S}_*/\mathbf{C}_*$, to the space of circular permutations $\mathbf{SC} \simeq BU(1) = K(\mathbb{Z}, 2)$, which yielded a local binary cocycle for the first Chern class $c_1$.

In this section, we consider unoriented circle bundles with structure group $O(2)$. We generalize Mn\"ev's construction to these bundles using marked necklaces and the simplicial set $\mathbf{HD}$.

\subsection{Mn\"ev's construction: the classifying map for oriented bundles \texorpdfstring{$\mathbf{B} \to \mathbf{SC}$}{B -> SC}}

Recall the main elements of the construction of the classifying map for oriented bundles \cite{mnëv2019minimaltriangulationscirclebundles}.
We begin with a general trivialization lemma:

\begin{Lemma}\label{contracteble_coverage}
	Let $E \xrightarrow{p} B$ be a $G$-bundle with fiber $F$, and let $B$ be a paracompact Hausdorff space. Let $U_{\alpha}$ be a trivializing cover, and let $V_{\beta}$ be an arbitrary cover of the base by contractible sets. Then $p^{-1}(V_{\beta}) \cong V_{\beta} \times F$ for every $\beta$, so $V_{\beta}$ is also a trivializing cover.
\end{Lemma}
\begin{Proof*}
	Consider the inclusion $i_\beta: V_{\beta} \hookrightarrow B$. The pullback bundle $i_\beta^*E \to V_\beta$ is classified by a map $f: V_\beta \to BG$. Since $V_\beta$ is contractible, this map is homotopic to a constant map, and hence the principal bundle associated with $i_\beta^*E$ is trivial. Consequently, the bundle $i_\beta^* E \cong V_\beta \times F$ is also trivial.
\end{Proof*}

Lemma \ref{contracteble_coverage} immediately implies that, for every simplicial bundle $\mathbf{E} \to \mathbf{B}$, the inverse image of a closed simplex $|\mathbf{\Delta}[k]| \subset |\mathbf{B}|$ is trivial: $p^{-1}(|\mathbf{\Delta}[k]|) \approx |\mathbf{\Delta}[k]| \times F$.

Now let $\mathbf{p}: \mathbf{E} \to \mathbf{B}$ be a map of semi-simplicial sets satisfying the condition that the faces of base simplices are not identified with one another ($d_i(\sigma) \neq d_j(\sigma)$ for $i \neq j$), whose geometric realization is an oriented $U(1)$-bundle with fiber $S^1$. For each simplex of the base $x: \mathbf{\Delta}[k] \to \mathbf{B}$, the restriction $x^*\mathbf{E} \to \mathbf{\Delta}[k]$ is called an \textit{elementary oriented simplicial circle (s.c.) bundle}.

Over an interior point $u \in \operatorname{Int}(\mathbf{\Delta}[k])$, the inverse image is an oriented circle $S^1$. The simplices of maximal dimension $k+1$ in the total space $x^*\mathbf{E}$ cut out arcs on this circle. Each such $(k+1)$-simplex has exactly one edge that collapses to a vertex $v \in \{0, 1, \dots, k\}$ under projection onto the base. Recording the vertex numbers in the order of traversal of the oriented circle gives a cyclic word in the vertex numbers:
\begin{equation*}
	\mathcal{N} = (a_0, a_1, \dots, a_{n-1}), \qquad a_m \in \{0, 1, \dots, k\}.
\end{equation*}
The word $\mathcal{N}$ is defined up to a cyclic shift of the starting point and therefore defines an \textit{oriented necklace} as an orbit under the action of the cyclic group $C_n = \langle (0\, 1\, \dots\, n-1) \rangle$.

If each vertex $0, 1, \dots, k$ occurs in the necklace exactly once ($n = k+1$), the necklace is called \textit{minimal}. A minimal necklace defines a circular permutation $\sigma \in S_{k+1}/C_{k+1} = SC_k$.

For a minimal bundle, assigning to each base simplex the necklace over it defines a simplicial map:
\begin{equation}
	\mathbf{f}_{\mathbf{C}}: \mathbf{B} \longrightarrow \mathbf{SC},
\end{equation}
where $\mathbf{SC} = \mathbf{S}_* / \mathbf{C}_*$ is the simplicial set of circular permutations, whose geometric realization is homotopy equivalent to $BU(1) \simeq K(\mathbb{Z}, 2)$. Its integral cohomology in dimensions $1$ and $2$ is
\begin{equation*}
    H^1(\mathbf{SC};\mathbb{Z})=0,\qquad
    H^2(\mathbf{SC};\mathbb{Z})\cong\mathbb{Z}.
\end{equation*}
The integral binary cocycle $c_{01}$ from \cite{mnëv2019minimaltriangulationscirclebundles} represents a generator $c_1$ of the second group. Its values are $0$ and $1$, and the pullback $[\mathbf{f}_{\mathbf{C}}^*c_{01}]$ represents the first Chern class of the bundle in $H^2(\mathbf{B};\mathbb{Z})$.

\subsection{Generalization: unoriented marked necklaces and elementary \texorpdfstring{$O(2)$}{O(2)}-bundles}

We now turn to the general case of locally trivial circle bundles with structure group $O(2)$. The main difference from Mn\"ev's construction is that the transition functions of an $O(2)$-bundle may reverse the orientation of the circle.

Let $\mathbf{p}: \mathbf{E} \to \mathbf{B}$ be a map of semi-simplicial sets, let the base $\mathbf{B}$ satisfy $d_i(\mathbf{\Delta}[k]) \neq d_j(\mathbf{\Delta}[k])$ for all $i \neq j$, and let the geometric realization $|\mathbf{p}|$ be an arbitrary $O(2)$-bundle $S^1 \hookrightarrow |\mathbf{E}| \twoheadrightarrow |\mathbf{B}|$.

For a simplex of the base $x: \mathbf{\Delta}[k] \to \mathbf{B}$, we call the pullback $x^*\mathbf{E} \to \mathbf{\Delta}[k]$ an \textit{elementary unoriented s.c.\ bundle}. Choose an arbitrary orientation of the fiber circle over the given simplex $\mathbf{\Delta}[k]$.

\begin{Definition}
	Let $\mathbf{R} \xrightarrow{\mathbf{e}} \mathbf{\Delta}\left[ k \right]$ be an elementary s.c.\ bundle with $n+1 \geq k+1$ simplices in the maximal dimension $k+1$. Take a point in general position $u \in \operatorname{Int}(\mathbf{\Delta}\left[ k \right])$. The inverse image $\mathbf{e}^{-1}(u)$ is a circle oriented according to the locally chosen orientation over this simplex. The simplices of the total space $\mathbf{R}$ intersect this circle and cut out arcs on it.
	
	To each simplex $\mathbf{\Delta}[k+1] \in \mathbf{R}$, assign:
	\begin{enumerate}
		\item The number of the vertex $a_m \in \{0, 1, \dots, k\}$ to which its collapsing edge degenerates under projection onto the base;
		\item A sign $i_m \in \{\pm 1\}$, equal to $+1$ if the orientation induced at this vertex from $\mathbf{\Delta}[k]$ agrees with the local orientation fixed over the vertex, and equal to $-1$ otherwise.
	\end{enumerate}
	Recording the resulting pairs successively along the circle over the point $u$ in its chosen direction gives a pair of tuples:
	\begin{equation*}
		\left [(a_0, a_1, \dots, a_n), (i_0, i_1, \dots, i_n) \right ], \qquad a_m \in \{0, \dots, k\}, \; i_m = \pm 1.
	\end{equation*}
	This object is called an unoriented marked necklace over a simplex of the base.
\end{Definition}

\begin{figure}[h!]
	\centering
	\includegraphics[width=0.7\textwidth]{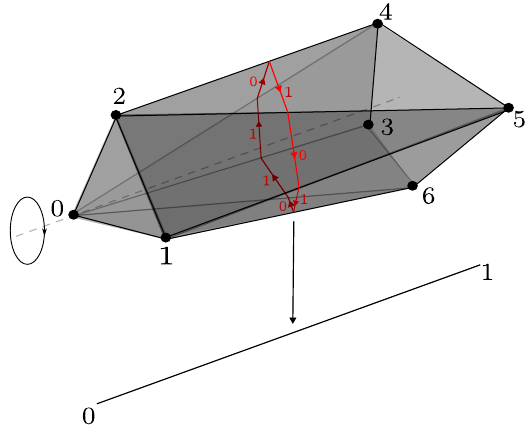}
	\caption{An example of an elementary s.c.\ bundle over an interval. If the fiber is oriented clockwise, the corresponding necklace is $[(1, 0, 1, 0, 1, 1, 0), (1, -1, 1, -1, -1, 1, 1)]$.}
\end{figure}

Let us examine the symmetry group of an unoriented marked necklace:
\begin{enumerate}
	\item Changing the starting simplex for the traversal of the circle corresponds to shifting the word by the cyclic permutation $\tau = (0\, 1\, \dots\, n) \in C_{n+1}$.
	\item Reversing the arbitrarily chosen local orientation of the fiber reverses the order in which the arcs of the circle are traversed: $(a_0, a_1, \dots, a_n) \mapsto (a_0, a_n, \dots, a_1)$, and simultaneously changes all orientation signs: $i_m \mapsto -i_m$.
\end{enumerate}
Reversing the orientation of the fiber corresponds to the action of the involution
\begin{equation*}
    \omega_{n+1}=[(n,n-1,\ldots,0),(-1,-1,\ldots,-1)]\in H_{n+1},
\end{equation*}
which reverses the order of the arcs and changes all signs.
Consequently, an unoriented marked necklace is uniquely defined up to the right action of the dihedral group $D_{n+1} = \langle \tau_{n+1}, \omega_{n+1} \rangle \subset H_{n+1}$.

\subsection{Dihedral permutations and the simplicial map \texorpdfstring{$\mathbf{B} \rightarrow \mathbf{HD}$}{B -> HD}}

\begin{Definition}
	An unoriented marked necklace of length $k+1$ over the simplex $\mathbf{\Delta}[k]$ is called minimal if each color $i \in \{0, 1, \dots, k\}$ occurs in it exactly once.
\end{Definition}

A minimal necklace defines a right coset in the $(k+1)$-st hyperoctahedral group $H_{k+1}$ by the dihedral subgroup $D_{k+1}$:
\begin{equation*}
	\theta \in H_{k+1} / D_{k+1} = HD_k.
\end{equation*}
These cosets are precisely the $k$-dimensional simplices of the simplicial set $\mathbf{HD} = \mathbf{H}_* / \mathbf{D}_*$.

Suppose that the bundle $\mathbf{E} \xrightarrow{\mathbf{p}} \mathbf{B}$ is minimal (the necklace over every simplex of the base is minimal). Construct the map:
\begin{equation}
	\mathbf{f}: \mathbf{B} \longrightarrow \mathbf{HD},
\end{equation}
which assigns to a simplex $\mathbf{\Delta}[k] \in \mathbf{B}$ the minimal dihedral necklace over it.
Since deleting the $i$-th face of the base $d_i \mathbf{\Delta}[k]$ corresponds to deleting the arc of color $i$ from the necklace, the map $\mathbf{f}$ commutes with the face operators $d_i$. Extending $\mathbf{f}$ to degenerate simplices by $\mathbf{f}(s_i x) = s_i(\mathbf{f}x)$ gives a well-defined map of simplicial sets.

\begin{Theorem}\label{classifying_map}
    Let $\mathbf{E}\xrightarrow{\mathbf{p}}\mathbf{B}$ be a minimal s.c.\ bundle, and let the markings of the necklaces be defined relative to fixed orientations of the fibers over the vertices of the base. Then $|\mathbf{f}|:|\mathbf{B}|\to|\mathbf{HD}|$ is a classifying map for $|\mathbf{p}|$. More precisely, the geometric realization of the pullback $\mathbf{f}^*\mathbf{H}_*$ is isomorphic to the principal $O(2)$-bundle associated with $|\mathbf{p}|$:
    \begin{equation*}
        |\mathbf{f}^*\mathbf{H}_*|\cong P(|\mathbf{E}|).
    \end{equation*}
    When working with semi-simplicial sets, degeneracies are freely added before taking the simplicial pullback; this does not change the geometric realizations.
\end{Theorem}
\begin{Proof*}
    Write
    \begin{equation*}
        P=|\mathbf{f}^*\mathbf{H}_*|
    \end{equation*}
    and consider the associated bundle
    \begin{equation*}
        F=P\times_{O(2)}S^1\longrightarrow|\mathbf{B}|.
    \end{equation*}
    Identify $S^1$ with $\mathbb{R}/\mathbb{Z}$. Denote by $R_\theta$ the rotation $z\mapsto z+\theta$ and by $\kappa$ the reflection $z\mapsto-z$. We shall prove that $F$ is isomorphic to the original bundle $|\mathbf{E}|$.

    Let $x$ be a $k$-simplex of the base, and let
    \begin{equation*}
        u=(t_0,\ldots,t_k)\in\operatorname{Int}(\Delta^k).
    \end{equation*}
    Consider a simplex $\tau_i$ of the total space that cuts out an arc of color $i$ in the fiber over $u$. Number its vertices so that the projection takes the form
    \begin{equation*}
        (r_0,\ldots,r_{k+1})\longmapsto
        (r_0,\ldots,r_{i-1},r_i+r_{i+1},r_{i+2},\ldots,r_{k+1}).
    \end{equation*}
    The inverse image of $u$ inside $\tau_i$ is parametrized by
    \begin{equation*}
        s\longmapsto
        (t_0,\ldots,t_{i-1},s,t_i-s,t_{i+1},\ldots,t_k),
        \qquad 0\leq s\leq t_i.
    \end{equation*}
    Thus, the arc of color $i$ can be assigned length $t_i$.

    Choose a representative
    \begin{equation*}
        h=[(a_0,\ldots,a_k),(\varepsilon_0,\ldots,\varepsilon_k)]
        \in H_{k+1}
    \end{equation*}
    of the necklace class $\mathbf{f}(x)$. It determines the direction of traversal of the circle and the order of its arcs. Choose the origin just before the arc of color $a_0$. The arc of color $a_r$ then occupies the interval
    \begin{equation*}
        [L_r(u),L_{r+1}(u)],
        \qquad
        L_r(u)=\sum_{\ell<r}t_{a_\ell}.
    \end{equation*}
    Since $L_{k+1}(u)=1$, this gives a parametrization of the fiber by the circle $\mathbb{R}/\mathbb{Z}$. Denote it by
    \begin{equation*}
        \Phi_h(u,-):S^1\longrightarrow|\mathbf{E}|_u.
    \end{equation*}
    When $t_i=0$, the arc of color $i$ has zero length and collapses to a point. These parametrizations therefore extend to the boundary of the simplex.

    Now describe the corresponding coordinates in $F$. By Lemma \ref{lemma_pullback_gamma}, the pullback of $P$ over the simplex $x$ is described by the realization of $E(hD_{k+1})$. The representative $h$ defines a section
    \begin{equation*}
        p_h(u)=[(x,h),u]
    \end{equation*}
    of the principal bundle over $\Delta^k$. Consequently, points of the associated bundle over this simplex can be written as
    \begin{equation*}
        [p_h(u),z],\qquad z\in S^1.
    \end{equation*}
    Assign to such a point
    \begin{equation*}
        \Psi_x([p_h(u),z])=\Phi_h(u,z).
    \end{equation*}
    Let us check that this definition is independent of the representative $h$.

    Multiplication in the geometric realization is given by
    \begin{equation*}
        [g,u]\cdot[d,P_g^{-1}u]=[gd,u].
    \end{equation*}
    This follows from the description of the action in \cite[Lemma~5.6]{CROSSED_SIMPLICIAL_GROUPS_AND_THEIR_ASSOCIATED_HOMOLOGY}; the construction of the multiplication is also discussed in \cite[Section~2.7]{mnëv2024kz2circularpermutations}. In our case,
    \begin{equation*}
        P_h^{-1}u=(t_{a_0},\ldots,t_{a_k}).
    \end{equation*}

    It suffices to consider right multiplication of $h$ by the generators of the dihedral group.

    For the cyclic shift
    \begin{equation*}
        \tau_{k+1}=[(1,\ldots,k,0),(1,\ldots,1)]
    \end{equation*}
    the point
    \begin{equation*}
        [\tau_{k+1},(v_0,\ldots,v_k)]\in|\mathbf{D}_*|
    \end{equation*}
    corresponds to the rotation $R_{v_0}$. Indeed, in the simplicial circle $\mathbf{C}_*$, the simplex $\tau_{k+1}$ is obtained from the unique nondegenerate $1$-simplex by merging the coordinates $v_1,\ldots,v_k$; the coordinate on the circle is $v_0$. Hence
    \begin{equation*}
        p_{h\tau_{k+1}}(u)=p_h(u)\cdot R_{t_{a_0}}.
    \end{equation*}

    In the original bundle, passing from $h$ to $h\tau_{k+1}$ moves the origin from the beginning of the arc of color $a_0$ to the beginning of the next arc. Consequently,
    \begin{equation*}
        \Phi_{h\tau_{k+1}}(u,z)
        =\Phi_h(u,z+t_{a_0}).
    \end{equation*}
    This agrees with the identification in the associated bundle:
    \begin{equation*}
        [p_{h\tau_{k+1}}(u),z]
        =[p_h(u),z+t_{a_0}].
    \end{equation*}

    For the reflection
    \begin{equation*}
        \omega_{k+1}=[(k,\ldots,0),(-1,\ldots,-1)]
    \end{equation*}
    the point $[\omega_{k+1},v]$ corresponds to the same element $\kappa\in O(2)$ for every $v$: all simplices $\omega_{k+1}$ are degeneracies of $\omega_1$. Therefore,
    \begin{equation*}
        p_{h\omega_{k+1}}(u)=p_h(u)\cdot\kappa.
    \end{equation*}
    The representative $h\omega_{k+1}$ reverses the order of the arcs and changes all signs. The origin remains at the same point of the circle, while the direction is reversed. Thus,
    \begin{equation*}
        \Phi_{h\omega_{k+1}}(u,z)=\Phi_h(u,-z),
    \end{equation*}
    which agrees with the equality
    \begin{equation*}
        [p_{h\omega_{k+1}}(u),z]=[p_h(u),-z].
    \end{equation*}

    Since the cyclic shift and the reflection generate $D_{k+1}$, the map $\Psi_x$ is independent of the chosen representative of the necklace. It is an isomorphism of bundles over $\Delta^k$.

    Let us check compatibility on faces. When $t_i=0$, the arc of color $i$ disappears in the original bundle, and the representative of the necklace becomes $d_i h$. At the same time, the identification in $P$ is
    \begin{equation*}
        [(x,h),\delta_i v]=[(d_i x,d_i h),v].
    \end{equation*}
    Hence the restriction of $\Psi_x$ to this face coincides with $\Psi_{d_i x}$. Independence of representatives ensures this compatibility even when different necklace representatives are chosen over adjacent simplices. The resulting maps glue to an isomorphism
    \begin{equation*}
        F\cong|\mathbf{E}|
    \end{equation*}
    over $|\mathbf{B}|$.

    In these coordinates, the transition functions of the two bundles coincide and are rotations or reflections. The transition functions of the corresponding principal $O(2)$-bundles therefore coincide as well. Hence
    \begin{equation*}
        |\mathbf{f}^*\mathbf{H}_*|\cong P(|\mathbf{E}|).
    \end{equation*}
    Finally, by Theorem \ref{general_coset_classifying_thm}, the bundle
    \begin{equation*}
        |\mathbf{H}_*|\longrightarrow|\mathbf{HD}|
    \end{equation*}
    is universal. Consequently, $|\mathbf{f}|$ is a classifying map for $|\mathbf{p}|$.
\end{Proof*}

\begin{Remark}[Relation to Mn\"ev's construction]
	If the $O(2)$-bundle $\mathbf{E} \to \mathbf{B}$ is orientable, the local orientations can be chosen consistently so that all signs in all necklaces are equal to $+1$: $(i_0, \dots, i_k) = (1, \dots, 1)$. In this case, the reflections $\omega$ do not act, the dihedral group $D_{k+1}$ reduces to the cyclic group $C_{k+1}$, and the constructed map $\mathbf{f}: \mathbf{B} \to \mathbf{HD}$ naturally factors through Mn\"ev's map:
	\[\begin{tikzcd}
		{\mathbf{B}} && {\mathbf{SC}} \\
		\\
		&& {\mathbf{HD}}
		\arrow["{\mathbf{f}_{\mathbf{C}}}", from=1-1, to=1-3]
		\arrow["\mathbf{f}"', from=1-1, to=3-3]
		\arrow["\iota", hook, from=1-3, to=3-3]
	\end{tikzcd}\]
	where $\iota: \mathbf{SC} \hookrightarrow \mathbf{HD}$ is the canonical simplicial embedding induced by the monomorphism $\mathbf{S}_* \hookrightarrow \mathbf{H}_*$.
\end{Remark}

\subsection{A combinatorial formula for the Stiefel--Whitney classes and reduction to the Chern cocycle}

The Stiefel--Whitney classes $\mathbf{f}^*w_1, \mathbf{f}^*w_2 \in H^*_{\Delta}(\mathbf{B}, \mathbb{Z}/2)$ are represented by pullbacks of the universal classes $w_1, w_2 \in H^*_{\Delta}(\mathbf{HD}, \mathbb{Z}/2)$ computed in Subsection \ref{sec_cohomology_HD}:
\begin{equation*}
	w_1(\left [(01),(1, 1)\right]_{ \circlearrowright}) = 0, \qquad w_1(\left [(01),(-1, 1)\right ]_{ \circlearrowright}) = 1,
\end{equation*}
and their values on two-dimensional simplices are given by the table:

\begin{table}[h!]
	\begin{center}
		\begin{tabular}{|l|c|c|c|}
			\hline
			2-simplex of the base $\tau \in H_3/D_3$ & $w_1 \smile w_1$ & $w_2$ & $w_1 \smile w_1 + w_2$ \\ \hline
			$\left [(012),(1,1,1)\right]_{\circlearrowright}$ \textit{(degenerate)}    & 0 & 0 & 0 \\ \hline
			$\left [(012),(1,1,-1)\right]_{\circlearrowright}$ \textit{(degenerate)}   & 0 & 0 & 0 \\ \hline
			$\left [(012),(1,-1,1)\right]_{\circlearrowright}$                      & 1 & 1 & 0 \\ \hline
			$\left [(012),(1,-1,-1)\right]_{\circlearrowright}$                     & 0 & 1 & 1 \\ \hline
			$\left [(012),(-1,1,1)\right]_{\circlearrowright}$ \textit{(degenerate)}  & 0 & 0 & 0 \\ \hline
			$\left [(012),(-1,1,-1)\right]_{\circlearrowright}$                     & 1 & 0 & 1 \\ \hline
			$\left [(012),(-1,-1,1)\right]_{\circlearrowright}$                     & 0 & 1 & 1 \\ \hline
			$\left [(012),(-1,-1,-1)\right]_{\circlearrowright}$                    & 0 & 1 & 1 \\ \hline
		\end{tabular}
		\caption{Values of characteristic cocycles on dihedral 2-simplices}
	\end{center}
\end{table}

In the oriented case, the local orientations can be chosen consistently so that all signs are equal to $+1$. Then $\mathbf{f}$ factors through $\mathbf{f}_{\mathbf{C}}:\mathbf{B}\to\mathbf{SC}$. On these simplices, $w_1$ is zero, and $w_2$ takes the value $1$ only on the coset
\begin{equation*}
    [(012),(-1,-1,-1)]_{\circlearrowright}
       =[(210),(1,1,1)]_{\circlearrowright}.
\end{equation*}
Thus $\iota^*w_2=c_1\bmod2$, where $c_1=[c_{01}]\in H^2(\mathbf{SC};\mathbb{Z})$. In particular, for an oriented bundle,
\begin{equation*}
    \mathbf{f}^*w_2=c_1(|\mathbf{p}|)\bmod2.
\end{equation*}
Here we compare the reduction of the integral Chern class with the Stiefel--Whitney class with coefficients in $\mathbb{Z}/2$.

\subsection{Reduction of bundles to minimal ones: spindle contraction}

We show that an arbitrary elementary s.c.\ bundle can always be reduced to a minimal one, preserving the homotopy type of its geometric realization. The construction generalizes the spindle contraction of \cite{mnëv2019minimaltriangulationscirclebundles} to unoriented marked necklaces.

Consider the arrow category $Arr\underline{\widehat{\mathbf{\Delta}}}$: its objects are triples $(X, Y, f)$, where $X, Y$ are semi-simplicial sets and $f: X \to Y$ is a morphism, and its morphisms are pairs of arrows making the following square commute:
\[\begin{tikzcd}
	X && Y \\
	\\
	{X'} && {Y'}
	\arrow["f", from=1-1, to=1-3]
	\arrow["{\phi_X}"{description}, from=1-1, to=3-1]
	\arrow["{\phi_Y}"{description}, from=1-3, to=3-3]
	\arrow["{f'}", from=3-1, to=3-3]
\end{tikzcd}\]

\begin{Definition}\cite{mnëv2019minimaltriangulationscirclebundles}
	Two s.c.\ bundles $\mathbf{p}, \mathbf{q}$ are called strongly concordant if there is an s.c.\ bundle $\mathbf{h}$ over $\mathbf{B} \times \mathbf{\Delta}[1]$ whose restrictions to $\mathbf{B} \times \{0\}$ and $\mathbf{B} \times \{1\}$ coincide with $\mathbf{p}$ and $\mathbf{q}$, respectively.
\end{Definition}

Strongly concordant s.c.\ bundles have isomorphic geometric realizations as bundles.

\begin{Theorem}\label{contractions}
	Every s.c.\ bundle is strongly concordant to a minimal s.c.\ bundle determined by freely choosing a single arc in each fiber circle over the vertices of the base $\mathbf{B}_0$.
\end{Theorem}
\begin{Proof*}
	Let $v \in \mathbf{B}_0$ be a vertex of the base, let $c(v)$ be the fiber circle over $v$, and let $a \in c(v)$ be an arc. Consider the star $st(a) \to \mathbf{E}$ and the star $st(v) \to \mathbf{B}$. The projection $\mathbf{p}$ induces the map of stars $sp(a): st(a) \to st(v)$:
	\[\begin{tikzcd}
		{st(a)} && {\mathbf{E}} \\
		&&& {sp(a):} \\
		{st(v)} && {\mathbf{B}}
		\arrow[from=1-1, to=1-3]
		\arrow["{\mathbf{p'}}"', from=1-1, to=3-1]
		\arrow["{\mathbf{p}}", from=1-3, to=3-3]
		\arrow[from=3-1, to=3-3]
	\end{tikzcd}\]
	
	The projection onto the base also defines a morphism in the category $Arr\underline{\widehat{\mathbf{\Delta}}}$:
	\[\begin{tikzcd}
		{st(v)} && {st(a)} \\
		&&& {\underline{sp(a)}:} \\
		{st(v)} && {st(v)}
		\arrow["id"', from=1-1, to=3-1]
		\arrow["{\mathbf{p'}}"', from=1-3, to=1-1]
		\arrow["{\mathbf{p'}}", from=1-3, to=3-3]
		\arrow["id", from=3-3, to=3-1]
	\end{tikzcd}\]
	
	Define the spindle contraction $\mathbf{p}/a$ as the colimit in $Arr\underline{\widehat{\mathbf{\Delta}}}$ of the diagram:
	\[\begin{tikzcd}
		{\mathbf{p'}} && {\mathbf{p}} \\
		\\
		{Id_{st(v)}} && {\mathbf{p}/a}
		\arrow["{\underline{sp(a)}}"', from=1-1, to=3-1]
		\arrow["{sp(a)}"', from=1-1, to=1-3]
		\arrow[dashed, from=1-3, to=3-3]
		\arrow[dashed, from=3-1, to=3-3]
	\end{tikzcd}\]

	\begin{figure}[h!]
		\centering
		\includegraphics{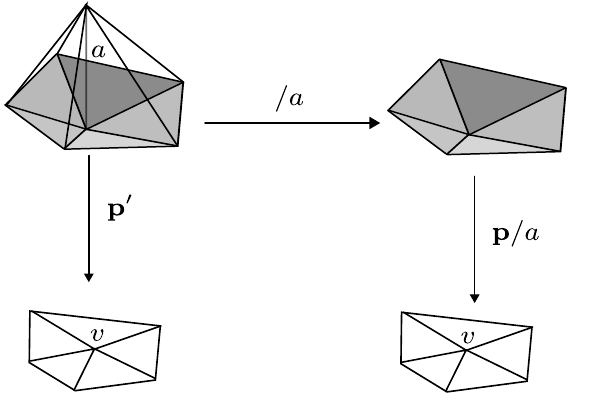}
		\caption{Illustration of spindle contraction}
	\end{figure}

	In terms of necklaces, the spindle contraction of an arc $a$ corresponds to deleting the arc $a$ from all marked necklaces that contain $v$ as a vertex. The system of necklaces remains well-defined as long as $a$ is not the only remaining arc in the circle over $v$.
	
	Consider the cylinder bundle $\mathbf{E} \times \mathbf{\Delta}[1] \to \mathbf{B} \times \mathbf{\Delta}[1]$. Keep the original bundle $\mathbf{p}$ on the fiber over $\{0\}$, and successively contract all extra arcs in all fiber circles on the fiber over $\{1\}$. The result is a minimal bundle strongly concordant to the original one.
	
	To pass from an arbitrary bundle to a minimal one, choose an arc in each circle over each zero-dimensional simplex and contract all the others. The result is a minimal bundle strongly concordant to the original one.\cite[Lemma 5]{mnëv2019minimaltriangulationscirclebundles}
\end{Proof*}

\newcommand{\PrintEnglishPostscript}{%
    \par\vfill
    \noindent
    \begin{minipage}{\linewidth}
        \footnotesize
        P.S. After the main results had been obtained and the main text written, ChatGPT 6.1 Sol was used to edit this paper.
    \end{minipage}\par
}

\nocite{*}
\newpage
\bibliography{references}
\PrintEnglishPostscript
\end{document}